\documentclass[reqno, 12pt]{amsart}
\usepackage{hyperref}
\usepackage{amsmath, amsthm, amssymb, mathtools, graphicx, paralist, color}
\usepackage{tikz}
\usetikzlibrary{arrows.meta,decorations.markings,calc}
\usepackage{indentfirst}
\usepackage{appendix}
\usepackage{listings}
\usepackage{hyphenat}
\usepackage{calrsfs}
\usepackage{enumerate}
\usepackage{tikz-cd}
\usepackage{mathrsfs}
\usepackage{comment}
\hypersetup{
  hidelinks,
  pdftitle={A bias phenomenon on hyperbolic surfaces with small spectral gap},
  pdfauthor={Claire Burrin, Marios Voskou}
}
\newtheorem{conjecture}{Conjecture}
\newtheorem{corollary}{Corollary}
\newtheorem{theorem}{Theorem}
\newtheorem{lemma}{Lemma}
\newtheorem{proposition}{Proposition}
\theoremstyle{remark}
\newtheorem{remark}{Remark}
\usepackage[utf8]{inputenc}
\usepackage{listings}

\def\R{\ensuremath\mathbb{R}}

\def \hGh {{H \backslash \Gamma \slash H}}

\def \g {\gamma}

\newcommand{\bpm}{\begin{pmatrix}}
\newcommand{\epm}{\end{pmatrix}}

\usepackage[
backend=biber,
style=alphabetic,
sorting=nyt
]{biblatex}
\title[A bias phenomenon on hyperbolic surfaces with small spectral gap]{A bias phenomenon on hyperbolic surfaces\\ with small spectral gap}
\author{Claire Burrin }
\address{Institute of Mathematics, University of Zurich, 8057 Zurich, Switzerland}
\email{claire.burrin@math.uzh.ch}
\author{Marios Voskou }
\address{Alfr\'{e}d R\'{e}nyi Institute of Mathematics, POB 127, Budapest H-1364, Hungary}
\email{voskou.marios@renyi.hu}
\date{\today}

\begin{document}

\begin{abstract}
Fix an oriented primitive closed geodesic $l$ on a closed oriented hyperbolic surface. An orthogeodesic to $l$ is an oriented geodesic segment that is perpendicular to $l$ at both endpoints. Each orthogeodesic returns to $l$ either from the same side as it departed or from the opposite side. We prove that there is no eventual bias towards either same-side or opposite-side returns for surfaces with sufficiently large spectral gap while in the presence of small eigenvalues, same-side bias occurs for a density-one set of base geodesics $l$.
\end{abstract}
\maketitle
\section{Introduction} \label{section:intro}
Let $M$ be a closed oriented hyperbolic surface of genus $g\geq 2$ and fix an oriented primitive closed geodesic $l$ on $M$. An orthogeodesic to $l$ is an oriented geodesic segment that is perpendicular to $l$ at both endpoints. Intermediate crossings, even orthogonal ones, are allowed, and the family of all orthogeodesics to $l$, ordered by hyperbolic length, is countable, for any choice of base $l$. There are no further restrictions on $l$; the base geodesic does not need to be simple or separating.

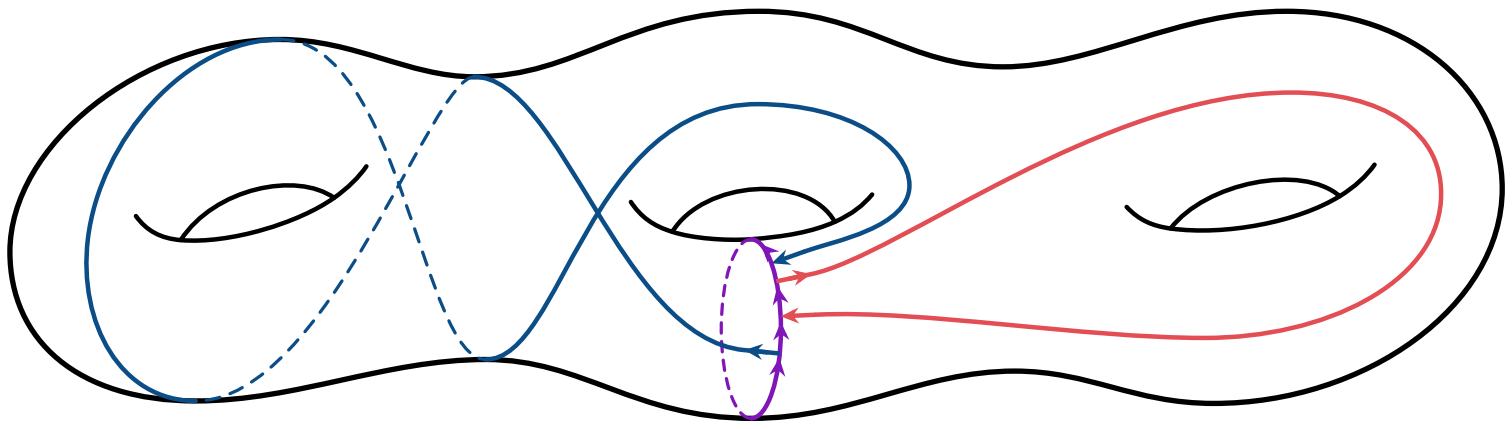
\begin{figure}[htbp]
    \centering
    \begingroup
\definecolor{curveBlue}{HTML}{0B4D86}%
\definecolor{curveRed}{HTML}{E34D54}%
\definecolor{curvePurple}{HTML}{8015B8}%
\resizebox{.6\linewidth}{!}{%
\begin{tikzpicture}[
  x=7mm,y=7mm,line cap=round,line join=round,
  outline/.style={draw=black,line width=1.28pt},
  rim/.style={draw=black,line width=1.08pt},
  strand/.style={line width=1.08pt},
  hidden part/.style={line width=.78pt,dash pattern=on 3.3pt off 2.6pt},
  directed/.style={strand,line cap=butt,-{Stealth[length=4.35pt,width=3.8pt]}}
]
  % The silhouette and the blue curve share the four turning points.
  \coordinate (NW) at (3.26,4.57);
  \coordinate (SW) at (2.24,.21);
  \coordinate (NE) at (5.60,4.12);
  \coordinate (SE) at (5.74,.71);
  \coordinate (foot) at (8.95,0);
  \coordinate (lip) at (8.93,2.16);

  \draw[outline]
    (NW) .. controls (4.16,4.57) and (4.81,4.12) .. (NE)
    .. controls (6.86,4.12) and (7.43,4.91) .. (9.04,4.91)
    .. controls (10.31,4.91) and (10.82,4.24) .. (11.98,4.24)
    .. controls (13.08,4.24) and (14.07,4.91) .. (15.40,4.91)
    .. controls (16.94,4.91) and (18.00,3.94) .. (18.00,2.77)
    .. controls (18.00,1.36) and (16.35,.18) .. (14.52,.18)
    .. controls (13.55,.18) and (13.03,.57) .. (12.12,.57)
    .. controls (10.98,.57) and (10.17,0) .. (foot)
    .. controls (7.53,0) and (6.92,.71) .. (SE)
    .. controls (4.53,.71) and (3.46,.21) .. (SW)
    .. controls (.82,.21) and (0,.94) .. (0,2.01)
    .. controls (0,3.29) and (1.58,4.57) .. cycle;

  % Each handle has a slightly different tilt and depth.
  \draw[rim] (1.52,2.44)
    .. controls (1.65,2.26) and (1.82,2.17) .. (2.06,2.15)
    .. controls (2.65,2.10) and (3.49,2.36) .. (3.91,2.66)
    .. controls (4.08,2.78) and (4.21,2.91) .. (4.30,3.04);
  \draw[rim] (2.06,2.15) .. controls (2.47,2.78) and (3.46,2.98) .. (3.91,2.66);

  \draw[rim] (7.49,2.61)
    .. controls (7.61,2.43) and (7.76,2.32) .. (7.99,2.25)
    .. controls (8.23,2.17) and (8.64,2.14) .. (lip)
    .. controls (9.35,2.19) and (9.68,2.25) .. (9.95,2.37)
    .. controls (10.17,2.47) and (10.29,2.57) .. (10.40,2.70);
  \draw[rim] (7.99,2.25) .. controls (8.37,2.87) and (9.62,2.96) .. (9.95,2.37);

  \draw[rim] (13.47,2.55)
    .. controls (13.62,2.39) and (13.78,2.32) .. (14.00,2.29)
    .. controls (14.66,2.20) and (15.54,2.37) .. (16.04,2.68)
    .. controls (16.22,2.79) and (16.36,2.92) .. (16.46,3.06);
  \draw[rim] (14.00,2.29) .. controls (14.42,2.84) and (15.58,3.08) .. (16.04,2.68);

  % Elliptical meridian. Adjust rx to change its width.
  \def\cx{8.94}
  \def\cy{1.08}
  \def\rx{0.36}
  \def\ry{1.08}
  \def\stepLen{0.43}
  \draw[curvePurple,hidden part,dash pattern=on 2.5pt off 2pt]
    (\cx,2.16) arc[start angle=90,end angle=270,x radius=\rx,y radius=\ry];
  \draw[curvePurple,strand,decoration={markings,
    mark=between positions 0.355 and 0.72 step 0.18 with
      {\arrow{Stealth[length=4.35pt,width=3.8pt]}},
    mark=at position 0.945 with
      {\arrow{Stealth[length=4.35pt,width=3.8pt]}}},
    postaction={decorate}]
    (\cx,0) arc[start angle=-90,end angle=90,x radius=\rx,y radius=\ry];

  % Normalize the ellipse normal at each of the four contact points.
  \foreach \ang/\contact/\outer/\side in {
    47/blueIn/blueInTail/1,-16/blueOut/blueOutTip/-1,
    8/redIn/redInTail/1,32/redOut/redOutTip/1}{
    \coordinate (\contact) at
      ({\cx+\rx*cos(\ang)},{\cy+\ry*sin(\ang)});
    \pgfmathsetmacro{\normalangle}{atan2(\rx*sin(\ang),\ry*cos(\ang))}
    \coordinate (\outer) at
      ($(\contact)+({\side*\stepLen*cos(\normalangle)},
                    {\side*\stepLen*sin(\normalangle)})$);
  }

  % Blue path. The dashed branches cross on the back of the left handle.
  \draw[curveBlue,hidden part] (NE)
    .. controls (5.09,4.12) and (3.82,.21) .. (SW);
  \draw[curveBlue,hidden part] (NW)
    .. controls (4.72,4.57) and (4.97,.71) .. (SE);
  \draw[curveBlue,strand] (SW)
    .. controls (1.34,.21) and (.82,1.14) .. (.94,2.16)
    .. controls (1.08,3.35) and (2.12,4.57) .. (NW);
  \draw[curveBlue,strand] ($(blueOut)!.35!(blueOutTip)$) -- (blueOutTip)
    .. controls ($(blueOutTip)!-3.5!(blueOut)$) and (6.65,4.12) .. (NE);
  \draw[curveBlue,strand] (SE)
    .. controls (6.67,.71) and (6.96,3.79) .. (9.02,3.79)
    .. controls (10.13,3.79) and (10.85,3.28) .. (10.85,2.81)
    .. controls (10.85,2.30) and ($(blueInTail)!-.85!(blueIn)$) .. (blueInTail);

  % Red path around the right opening.
  \draw[curveRed,strand] ($(redOut)!.35!(redOutTip)$) -- (redOutTip)
    .. controls ($(redOutTip)!-2.5!(redOut)$) and (13.17,3.93) .. (15.46,3.93)
    .. controls (16.54,3.93) and (17.32,3.47) .. (17.26,2.62)
    .. controls (17.19,1.63) and (15.87,.97) .. (14.41,.97)
    .. controls (12.92,.97) and ($(redInTail)!-3!(redIn)$) .. (redInTail);

  % The tips of the incoming arrows and the tails of the outgoing ones
  % lie on the solid purple centreline. Flat caps prevent any overhang.
  \draw[curveRed,directed]  (redOut) -- (redOutTip);
  \draw[curveRed,directed]  (redInTail) -- (redIn);
  \draw[curveBlue,directed] (blueOut) -- (blueOutTip);
  \draw[curveBlue,directed] (blueInTail) -- (blueIn);
\end{tikzpicture}%
}%
\endgroup%
   \caption{The base geodesic $l$ is shown in purple. In red, an orthogeodesic to $l$ with same-side return; in blue, an orthogeodesic to $l$ with opposite-side return.}\label{fig:orthogeodesics}
\end{figure}

Within this family, a dichotomy arises between the orthogeodesics that eventually\footnote{ Intermediate crossings, even orthogonal ones, are allowed.} return to $l$ on the same side from which they departed and those orthogeodesics that return to $l$ on the opposite side (Figure \ref{fig:orthogeodesics}). The question we consider is whether for all sufficiently long orthogeodesics to $l\subset M$ there is an eventual, persistent, bias towards one side or the other.

To make this question precise, we introduce two counting functions $N_l^-(X)$ and $N_l^+(X)$, which count the number of orthogeodesics with length $\ell$ bounded by $\cosh(\ell)\leq X$ that have, respectively, only same-side final return or only opposite-side final return. Both counts have the same asymptotic growth, namely
$$
N_l^\pm(X) \sim \frac{ \ell(l)^2}{\pi \mathrm{vol}(M)} X
\qquad \text{as }X\to\infty.$$
We say that there is an eventual bias if there exists $X_0$ such that for all $X> X_0$ the difference $N_l^\Delta(X) \coloneqq N^+_l(X)-N^-_l(X)$ has constant sign. For instance, an eventual same-side bias means that $N_l^\Delta(X)<0$ for every $X>X_0$.

In this guise, the bias question translates into a counting problem for hyperbolic double cosets in torsion-free cocompact Fuchsian groups. As is typical, the Laplace spectrum of the surface partly controls the resulting count. Our first result is that a sufficiently large spectral gap prevents any eventual bias. 

\begin{theorem}\label{thm:infinitely many sign changes}
Let $M$ be a closed hyperbolic surface of genus $g\geq2$ with $\lambda_1(M)>1/4$, and let $l$ be any choice of oriented primitive closed geodesic. Then there exist $X_0>0$ and $C>1$ such that, for every $X>X_0$, the function $N_l^\Delta(x)$ has a sign change in the window $x\in [X,CX]$. In particular, $N_l^\Delta(x)$ has $\gg \log(X)$ sign changes over $x\leq X$. 
\end{theorem}

The existence of small non-zero eigenvalues $\lambda_j \leq 1/4$ tends to have a distorting effect in geodesic counting problems --- starting with the prime geodesic theorem. Nonetheless, small eigenvalues are to be contended with; starting with a fixed hyperbolic surface $M$ and pinching a simple separating closed geodesic sufficiently will produce a hyperbolic surface $M'$ (of same genus) with $\lambda_1(M')<1/4$. A surprising bias phenomenon emerges in the presence of small eigenvalues for a generic choice of base $l$.

\begin{theorem}\label{thm:below1/4}
Let $M$ be a closed hyperbolic surface of genus $g\geq2$ with $\lambda_1(M)\leq 1/4$. Then the following hold:
\begin{enumerate}
\item[\textup{(a)}] there is no primitive closed geodesic $l$ whose orthogeodesics display an eventual bias towards opposite-side returns;
\item[\textup{(b)}] if $0<\lambda_1<2/9=0.\overline{2}$, then there exists a density-one collection of primitive closed geodesics $l$ whose orthogeodesics display an eventual bias towards same-side returns, i.e., if $\mathcal{B}$ denotes the set of primitive closed geodesics whose orthogeodesics display an eventual same-side bias, then
 \begin{align*}
 \lim_{L\to\infty} \frac{|\{l\in \mathcal{B}: \ell(l)\leq L\}|}{|\{l \text{ primitive closed}: \ell(l)\leq L\}|} = 1.
 \end{align*}
\end{enumerate}
\end{theorem}

The restriction in Theorem \ref{thm:below1/4} of the $\lambda_1$-range to $(0,2/9)$ is an artefact of the method of proof. We can avoid this restriction if we allow for weaker notions of sign bias. We investigate two such notions. In the first one, we settle for $N_l^{\Delta}(x) < 0$ on a set of full density, rather than for all $x$ large enough.
\begin{theorem}\label{thm:fullmeasure}
    Let $M$ be a closed hyperbolic surface of genus $g\geq2$ with $\lambda_1(M)\leq 1/4$. There exists a density-one collection of primitive closed geodesics $l$ for which 
    $$
    \lim_{X\to\infty} \frac{\mathrm{Leb}(\{x\in(0,X]: N_l^\Delta(x) <0\})}{X} =1.
    $$
\end{theorem}

For the second weaker notion of bias, we replace $N_{l}^\pm(X)$ by  smoothed counting functions. Let $
\psi\in C_c^\infty([0,\infty))$ be a nonnegative function satisfying
$\int_0^\infty\psi(t)\,dt=1$ and define
\begin{align*} \label{definitionofnpsi}N^{\pm}_{\psi,l}(X) &:=\int_{0}^{\infty}N_{l}^{\pm}(Xt)\psi(t) \, dt,\\
 N^{\Delta}_{\psi,l}(X) &:=N^{+}_{\psi,l}(X)-N^{-}_{\psi,l}(X). \end{align*}
We say that the orthogeodesics to $l$ display an eventual \emph{smoothed} bias towards same-side returns if, for every such $\psi$, there exists an $X_0$ such that, for all $X>X_0$, the difference $N^{\Delta}_{\psi,l}(X)$ is negative. We have the following theorem.
\begin{theorem}  \label{thm:smoothedcounting}
    Let $M$ be a closed hyperbolic surface of genus $g\geq2$. If $\lambda_1(M)\leq 1/4$, then there exists a density-one collection of primitive closed geodesics $l$ whose orthogeodesics display an eventual smoothed bias towards same-side returns. On the other hand, if $\lambda_1(M)>1/4$, then no primitive closed geodesic displays an eventual smoothed bias towards either side.
\end{theorem}

While the same-side bias showcased in Theorems \ref{thm:below1/4}(b), \ref{thm:fullmeasure}, \ref{thm:smoothedcounting} is generic in the sense that it is expected for almost any choice of base geodesic $l$, it is not universal. To show this, we build on Buser's classical construction of a genus $g$ surface with a maximal number of arbitrarily small eigenvalues \cite{Buser1977,OtalRosas2009}. We recall that for every closed hyperbolic surface $M$ of genus $g$, we have $\lambda_{2g-2}(M)>1/4$ \cite{OtalRosas2009}.

\begin{theorem} \label{thm:spectral-gap-no-bias}
For every $g\geq2$, there exists a closed hyperbolic surface of genus $g$ with arbitrarily small $\lambda_{2g-3}$, together with an oriented simple closed geodesic $l$ for which there is no eventual bias. In fact a sign change is guaranteed in every large enough geometric window as in the conclusion of Theorem \ref{thm:infinitely many sign changes}.
\end{theorem}

The existence of a (generic) eventual bias towards same-side returns is striking. The spectral expansion of the count $N_l^\Delta(X)$ identifies small eigenvalues of the Laplacian and their normal periods along the base geodesic $l$ as the source of this bias; see Theorem \ref{refcount}. Its geometric and dynamical meaning is less clear. Understanding how a smaller spectral gap leaves such a durable asymmetry in orthogonal returns --- and why the transition takes place at the spectral threshold $1/4$ --- deserves further investigation.

\section*{Acknowledgements}
The first author thanks Mingkun Liu for suggesting to consider smoothed bias, and Elias Dubno for discussions. The first author was supported by Swiss National Science Foundation Grant 201557, and the SNSF-ANR \emph{Equidistribution in Number Theory} grant 10003145. The second author was supported by the MTA--HUN-REN RI Lend\"{u}let Automorphic Research Group.

\section*{AI disclosure}
The authors used ChatGPT to proofread the manuscript, check calculations, improve the exposition, and simplify certain steps in the proofs. The authors take full responsibility for the content of the paper, including all mathematical results.

\section{Orthogeodesics and hyperbolic double cosets}

Fix a compact hyperbolic surface $M=\Gamma\backslash\mathbb{H}$, where $\Gamma<\mathrm{PSL}(2,\mathbb{R})$ is a torsion-free cocompact Fuchsian group. Let $l$ be an oriented primitive closed geodesic of length $\ell$. This base geodesic corresponds to the conjugacy class (in $\Gamma$) of a primitive hyperbolic element $h\in \Gamma$. Up to conjugating $\Gamma$ in $\mathrm{PSL}(2,\mathbb{R})$ we may assume that 
$$
h = \bpm e^{\ell/2} & 0 \\ 0 & e^{-\ell/2} \epm
$$
with axis the positive imaginary axis $I\coloneqq i\mathbb{R}_+$, oriented south to north. The axes of the elements in the conjugacy class of $h$ are given by 
$$
\{\gamma I : \gamma H \in \Gamma/H\},\qquad \text{where}\quad H=\mathrm{Stab}_\Gamma(I)=\langle h\rangle.
$$

Each oriented orthogeodesic to $l$ admits a lift to the universal cover whose starting point lies on $I$, with initial tangent vector perpendicular to $I$, and whose endpoint lies on $\gamma I$ with tangent vector perpendicular to it. A common perpendicular to two geodesics in $\mathbb{H}$ exists if and only if the two geodesics are ultraparallel. Moreover, the common perpendicular is unique and is the shortest geodesic segment connecting the two geodesics. We denote the common perpendicular from $I$ to $\gamma I$ by $\perp_{\gamma}$ and its length is given by $\ell(\perp_\gamma)=d_\mathbb{H}(I,\gamma I)$.

\begin{lemma} \label{lemma:disjoint}
Let $\gamma = (\begin{smallmatrix} a & b \\ c & d \end{smallmatrix}) \in \mathrm{SL}(2,\mathbb{R})$. The axes $I$ and $\gamma I$ are ultraparallel if and only if $ad>1$ or $ad<0$. In that case, the unique common perpendicular $\perp_\gamma$ has length given by $$\cosh \ell(\perp_\gamma) = |B(\gamma)|,$$
where $B(\gamma)=2ad-1=ad+bc.$
\end{lemma}
\begin{proof}
The endpoints of the axis $\gamma I$ are given by $u=\gamma(0)=\frac{b}{d}$ and $v=\gamma(\infty)=\frac{a}{c}$. The axes $I$ and $\gamma I$ are ultraparallel if and only if $uv=\tfrac{ab}{cd}>0$. This is equivalent to $abcd=ad(ad-1)>0$. The length computation can be found in \cite[Lemma 1]{mmw}.
\end{proof}

The sign of the product $ad$ controls whether the orthogeodesic has same-side or opposite-side return. Indeed, the direction of departure of the orthogeodesic is determined by the sign of $\gamma(\infty)=a/c$, while the direction of return is determined by the sign of $\gamma^{-1}(\infty)=-d/c$. We have $\gamma(\infty)\gamma^{-1}(\infty)=-ad/c^2$, and hence the product has a sign opposite to that of $ad$. 
In particular,
we have $ad>1$ if the corresponding orthogeodesic returns on the opposite side, and $ad<0$ if the corresponding orthogeodesic returns on the same side.

\begin{proposition}
There is a one-to-one correspondence between oriented orthogeodesics to $l$ and the set of double cosets 
$
\{ H\gamma H \in H\backslash \Gamma / H : ad>1 \text{ or } ad<0\}.
$ 
\end{proposition}
\begin{proof}
Let $\pi:\mathbb{H}\to M$ be the universal covering map. The presumed bijection is given by $H\gamma H\mapsto \pi(\perp_\gamma)$. The map is well-defined since for every $h_1,h_2\in H$, we have $\pi(\perp_{h_1\gamma h_2})  = \pi(\perp_{h_1\gamma})= \pi(h_1 \perp_\gamma)=\pi(\perp_\gamma)$. The map is injective since if $\pi(\perp_\gamma)=\pi(\perp_{\gamma'})$, then there exists $g\in \Gamma$ such that $\perp_{\gamma'}=g\perp_\gamma$. Since the endpoints of $\perp_{\gamma'}$ lie on the axes $I$ and $\gamma'I$, we must have $gI=I$ and $g\gamma I=\gamma'I$. Hence $g\in H$ and $H\gamma H = H\gamma'H$. The map is surjective since any oriented orthogeodesic to $l$ admits a lift to the universal cover whose endpoints lie on the axes of two elements in the conjugacy class of $h$, which are necessarily ultraparallel.
\end{proof}

For completeness, we record the following result.

\begin{lemma}
There are only finitely many distinct double cosets $H\gamma H$ satisfying $0\leq ad \leq 1$.
\end{lemma}
\begin{proof}
For every choice of integers $m,n\in \mathbb{Z}$, the double coset $H\gamma H$ contains the representative 
\begin{align*}
  h^{m+n}\gamma h^{m-n} = \bpm e^{m\ell} a & e^{n\ell} b \\ e^{-n\ell} c & e^{-m\ell} d\epm
\end{align*}
for some choice of integers $m,n\in\mathbb{Z}$. Suppose that $0\leq ad\leq 1$. We claim that we can choose $m,n$ such that each double coset has a representative in the compact set $K=\{ \gamma\in \mathrm{SL}(2,\mathbb{R})  : |a|,|b|,|c|,|d|\leq e^{\ell/2}\}$. Since $\Gamma$ is discrete, the intersection $K\cap \Gamma$ is finite.

Indeed, choose $m$ to be the largest integer such that $e^{m\ell} |a| < e^{\ell/2}$. In particular, $e^{m\ell}|a|\geq e^{-\ell/2}$. Then since $|ad|\leq 1$, we also obtain $e^{-m\ell}|d|\leq (e^{m\ell}|a|)^{-1} \leq e^{\ell/2}$. A similar argument can be made for the anti-diagonal entries using that $|bc| =|ad-1|\leq 1$.
\end{proof}

\section{Spectral counting of hyperbolic double cosets}\label{sec:counting function}

Henceforth, we suppress the dependence on the base geodesic $l$ whenever it is clear from the context. Based on the previous section, we consider the counting function
\begin{align*}
  N(X) \coloneqq  |\{ H\gamma H \in H\backslash \Gamma / H : \cosh \ell(\perp_\gamma)\leq X\}|,
\end{align*}
where we restrict the count to those double cosets $H\gamma H$ for which $I$ and $\gamma I$ are ultraparallel.
The problem of estimating $N(X)$ has been studied by various authors, including Good \cite{Good1983}, Martin--McKee--Wambach \cite{mmw}, and  Lekkas--Petridis \cite{lekkas2026}. Since $\Gamma$ is cocompact, the spectrum of the Laplacian on $\Gamma \backslash \mathbb{H}$ is discrete, with eigenvalues
$$
0=\lambda_0<\lambda_1\leq \lambda_2\leq \ldots \to \infty.
$$
We fix a complete orthonormal basis of corresponding real-valued $L^2$-eigenfunctions $\{u_j\}_j$. As is usual, we parametrize the eigenvalues by $\lambda_j=s_j(1-s_j)$ with $s_j=1/2+it_j$, where $t_j$ is either positive real or purely imaginary, depending on whether $\lambda_j>1/4$. More precisely, we either have $\hbox{Re}(s_j)=1/2$ (if $\lambda_j>1/4$), or $s_j \in [1/2,1]$ (if $\lambda_j\leq 1/4$).

\begin{theorem}[{\cite[Theorem 4]{Good1983}, \cite[Theorem 1.2]{lekkas2026}}] \label{thm:counting}
  $$
N(X) = \sum_{1/2< s_j \leq 1} \frac{\Gamma(s_j+1/2)\Gamma((s_j+1)/2)}{\Gamma(s_j/2)^3} \frac{2}{s_j(s_j-1/2)}\left| \int_l u_j\, ds\right|^2 X^{s_j} + O(X^{2/3}). 
$$
\end{theorem}

To distinguish between same-side and opposite-side returns, we introduce the signed counting functions
\begin{align*}
  N^\pm(X) \coloneqq |\{ H\gamma H \in H\backslash \Gamma / H : \cosh \ell(\perp_\gamma)\leq X, \, \mathrm{sign}(ad)=\pm 1 \}|. 
\end{align*}
We have 
\begin{align*}
  N(X)=N^+(X)+N^-(X)\quad \text{and} \quad N^\Delta(X)\coloneqq  N^+(X)-N^-(X).
\end{align*}
By Lemma 1, we have
$$
N^\Delta(X)=
\sum_{\substack{\gamma\in H\backslash\Gamma/H\\
1<|2ad-1|\le X}}\operatorname{sign}(ad).
$$
Hence, by Lemma 2, we have $N^\Delta(X)=N_4(X)+O(1)$, in the notation of [Vos26, Theorem 6]. We therefore obtain the following asymptotic formula.

\begin{theorem}[{\cite[Theorem 6]{voskou2026}}] \label{refcount} Let $M$ be a closed hyperbolic surface of genus $g\geq 2$ and let $l$ be a primitive closed geodesic on $M$ as earlier. 

For $N^{\Delta}(X)$ as above, we have the following asymptotic formula:
  $$N^{\Delta}(X)= - \sum_{1/2<s_j < 1}c(s_j) \lambda_j^{-1} \left(\int_l *du_j\right)^2 X^{s_j}+O\left(X^{2/3}\right),$$
  where 
  \begin{equation} 
    \label{defcj} c(s)=\frac{\pi(1-s)\Gamma(2s-1)}
{2^{3s-2}\Gamma(\frac{s+1}{2})^4} >0 \quad\text{for } s\in(1/2,1).
  \end{equation}
\end{theorem}
The 1-form $*du_j\in \Omega^1(M)$ can equivalently be described in terms of the directional derivative of $u_j$ in the direction of $\mathbf{n}$, i.e., 
\begin{align*}
*du_j \vert_l = \partial_{\bf n} u_j\, ds,
\end{align*}
where $ds$ is the hyperbolic arclength. The convention associated to the Hodge star operator $*$ is to choose the right normal. Since the factor is squared, it only measures the total increase of $u_j$ along some choice of consistently chosen (unit) normal along the parametrized closed geodesic $l$.
Throughout the remainder of the paper, we denote by
$$
    P_j=P_j(l):=\frac{1}{\sqrt{\lambda_j}}
    \int_l *du_j, \qquad j\geq 1,
$$
the normalised normal periods of the eigenfunctions $u_j$
along $l$. We also adopt the convention $P_0=0$. In the notation of \cite{voskou2026}, we have $P_j=-\hat{u}_{1,j}.$ We recall the following lemma regarding their average growth.
\begin{lemma}[{\cite[Lemma 13]{voskou2026}}]\label{lemma:periods} For $P_j$ defined as above, and $T \geq 1$, we have
$$ \sum_{0<t_j \leq T} P_j^2 \ll T.$$
    
\end{lemma}

We also recall the following conjecture regarding the best possible error term in the statement of Theorem \ref{refcount}.
\begin{conjecture} \label{halfcon}
    The error term $O(X^{2/3})$ can be improved to $O_{\epsilon}(X^{1/2+\epsilon})$.
\end{conjecture}
In its current form, the size of the error term has the effect that only the small eigenvalues $\lambda_j<2/9$ contribute to the intermediate terms. Under the proposed conjecture, we would expect to see all eigenvalues $\lambda_j<1/4$.

We observe that Theorem \ref{refcount} provides an analytic condition for same-side bias to occur, namely the existence of an exceptional eigenvalue $\lambda_j<2/9$ with $P_j \neq 0$. The next section is devoted to showing that this condition is satisfied for a density-one set of primitive closed geodesics $l$.

\section{Proof of Theorem \ref{thm:below1/4}(b)}

The key to the proof of Theorem \ref{thm:below1/4}(b) is the following result for Anosov manifolds in integral geometry.

\begin{theorem}[{\cite[Theorem 1.3]{DairbekovSharafutdinov2003}}]\label{thm:coboundaries}
Let $(M,g)$ be a closed Riemannian manifold with Anosov geodesic flow. If $\omega$ is a smooth 1-form on $M$ such that $\int_\gamma \omega=0$ for every closed geodesic $\g$, then $\omega$ is an exact form. 
\end{theorem}

Let $u\in C^\infty(M)$ be a non-constant eigenfunction of the Laplacian and suppose that we have $\int_l *du = 0$ for every closed geodesic $l$ on the surface. By Theorem \ref{thm:coboundaries}, the 1-form $*du$ is exact and in particular closed. Hence
\begin{align*}
0&=d(*du) = d(u_x dy -u_y dx)\\
&= (u_{xx}+u_{yy})\, dx\wedge dy\\
&= - \Delta u\, d\mu = -\lambda u\, d\mu,
\end{align*}
where we denote by $d\mu=\tfrac{dxdy}{y^2}$ the standard hyperbolic form. Since by assumption, $u$ is non-constant, we have $\lambda>0$. This gives a contradiction. This shows both that we can always find a closed (and therefore a primitive closed) geodesic $l$ such that $\int_l *du \neq 0$ and that for any non-constant eigenfunction of the Laplacian the 1-form $*du$ is not exact.

Under the latter condition, the distribution of the geodesic periods is known to admit a central limit theorem. Below we specialize the central limit theorem for periodic orbits of hyperbolic flows \cite[Theorem 1.1, in the form of Remark 6.4]{CantrellSharp2021} to our setting.

\begin{theorem} \label{thm:clt}
  Let $M$ be a closed hyperbolic surface and let $\omega$ be a smooth real 1-form that is not exact. Then the random variables $\ell(\gamma)^{-1/2}\int_\gamma \omega$ on the set of oriented primitive closed geodesics $\gamma$ of length $\ell(\gamma)\leq T$ converge in distribution to a normal distribution with mean 0 and variance $\sigma_\omega^2>0$ as $T\to\infty$. In particular, for each $y\in \R$, we have 
$$
\lim_{T\to\infty} \frac{|\{ \g : \ell(\gamma)\leq T, \int_\g \omega /\sqrt{\ell(\gamma)}\leq y\}|}{|\{ \g : \ell(\gamma)\leq T\}|} = \frac{1}{\sqrt{2\pi}\sigma_\omega} \int_{-\infty}^y e^{-t^2/(2\sigma_\omega^2)}\, dt.
$$
\end{theorem}

In particular, the set of primitive closed geodesics for which $\int_\g *du =0$ has density zero. It follows that, for a density-one collection of primitive closed geodesics, 
$$
N^\Delta(X)\sim-c(s_1)
\left(\sum_{\lambda_j=\lambda_1}P_j(l)^2\right)X^{s_1}
$$
as $X\to\infty$. This concludes the proof of Theorem \ref{thm:below1/4}(b).
\begin{remark}
For $\omega=*du$ as above, the variance $\sigma_\omega^2$ can be explicitly computed and is given by $\sigma_{*du}^2 = \frac{4}{\mathrm{vol}(M)}\frac{\Gamma((1+s)/2)\Gamma(1-s/2)}{\Gamma(s/2)\Gamma((1-s)/2)}\|u\|^2_{L^2(M)}$ with the standard parametrization $\lambda=s(1-s)$ for the eigenvalue $\lambda$ corresponding to the eigenfunction $u$.
\end{remark}
\section{A spectral expansion for averages of \texorpdfstring{$N^\Delta$}{N\string^Δ}}\label{section:asymptforaverage}
In this section, we obtain a spectral expansion for averages of $N^\Delta$ over intervals of varying length. We shall use this expansion to study sign changes of $N^\Delta$ (Theorem \ref{thm:infinitely many sign changes}) and to establish the mean-square estimate used in the proof of Theorem \ref{thm:fullmeasure}.

For $X\geq 2$, let
\begin{equation}
    \label{eq:hxaxdef}
H_X(s):=X\int_1^{1+1/X}u^s\,du
=X^{-s}\frac{(X+1)^{s+1}-X^{s+1}}{s+1}, \quad
\alpha_X(s):=c(s)H_X(s),\end{equation} where $c(s)$ is defined as in equation (\ref{defcj}). Furthermore, let 
$$\kappa_X:=\frac{\pi H_X(1/2)}{\sqrt{2}\Gamma(3/4)^4},
\qquad
\eta_X:=\pi+2-3\log2-\frac{H_X'(1/2)}{H_X(1/2)}.
$$
\begin{theorem} \label{thm:generalaverageexpansion} As $X\to\infty$, uniformly for $1\leq Y\leq X/2$, we have
$$
\begin{aligned}
\frac1Y\int_X^{X+Y}N^\Delta(u)\,du
={}&-\sum_{\substack{j\geq1\\\lambda_j\neq1/4}}
\left(\alpha_{X/Y}(s_j)X^{s_j}
+\alpha_{X/Y}(1-s_j)X^{1-s_j}\right)
P_j^{\,2}\\
&-\kappa_{X/Y}\left(\sum_{\lambda_j=1/4}
P_j^{\,2}\right)
X^{1/2}(\log X-\eta_{X/Y})\\
&+O\left(\log X+\frac{\sqrt X}{Y}\right).
\end{aligned}
$$
Furthermore, the series converges absolutely and, for $X \geq 2$ and $T\geq1$,
$$
\sum_{t_j>T}|\alpha_X(s_j)|P_j^{\,2}
\ll\frac{X}{\sqrt T}.
$$
\end{theorem}

To prove Theorem \ref{thm:generalaverageexpansion}, recall the following result from \cite[Theorem 7(c)]{voskou2026}, adapted to our setting.

\begin{theorem}[Relative trace formula] \label{modtrace} Let $\Gamma$ be a torsion-free cocompact Fuchsian group with at least one nontrivial primitive diagonal element $h$. Let $f:[1,\infty) \rightarrow \mathbb{R}$ be a real, continuous, piecewise differentiable function with exponential decay. We have
\begin{equation}\label{trace}
 \; \displaystyle  f(1)\ell+\sum_{\gamma \in \hGh-\mathrm{id}} B(\gamma)g\left(B^2(\gamma); f\right)=2\sum_{j=1}^\infty \lambda_jd^{(1)}_{t_j}(f) P_j^2,
\end{equation}
where $B(\gamma)= 2ad-1$, 
 $\ell$ is the hyperbolic length of $l=H \backslash I$,
\begin{equation*} g(u;f):=2\int_{ \sqrt{\mathrm{max}(u-1,0)}}^{\infty}  \frac{\left(xf\left( x^2+1  \right)\right)'}{\sqrt{x^2+1-u}}dx \end{equation*}

and, for $s=1/2+it$,
\begin{equation*} d^{(1)}_{t}(f):=\int_{0}^{\pi/2}\frac{\tan^2{v}}{\cos^2{v}} f\left(\frac{1}{\cos^2{v}}\right) \cdot {}_2F_1\left(\frac{s+1}{2},\frac{2-s}{2} \, ; \frac{3}{2} \, ; -\tan^{2}{v} \right)\, dv.\end{equation*}
\end{theorem}

As  in \cite[Section 5]{voskou2026}, there is a real, continuous, piecewise differentiable function $f_{X,Y}$ with $f_{X,Y}(1)=0$ and compact support such that

$$ g\left(u^2+1;f_{X,Y}\right) = \left\{
\begin{array}{lr}
      \displaystyle pu^2+q, & 0< u \leq \sqrt{2}, \\
     
     \displaystyle \frac{u^{-1}}{R-r}\int_{r}^{R} \mathbf{1}(u<v) \, dv, & \phantom{0}\phantom{<}u>\sqrt{2}, \\
\end{array} 
\right. $$
where $R=\sqrt{(X+Y)^2-1}, r=\sqrt{X^2-1}$ and
\begin{equation*}p 
= \frac{3\sqrt{2}}{8}\left( \frac{R\log{R}-r\log{r}}{R-r}-\frac{\log{2}}{2}\right), \qquad
q=\frac{1}{\sqrt{2}}-2p.
\end{equation*}
More precisely, in the notation of \cite[Section 5]{voskou2026}, our choice of the test function is $f=f_{X,Y}=f_4$. We apply Theorem \ref{modtrace} to $f_{X,Y}$.  We write $d_{t}^{(1)}(X,Y):=d_t^{(1)}(f_{X,Y})$. We have \begin{equation}\label{eq:traceapplied}
 \sum_{0<|B(\gamma)| \leq \sqrt{3}}B(\gamma)g\left(B^2(\gamma); f\right)+\sum_{|B(\gamma)| > \sqrt{3}} B(\gamma)g\left(B^2(\gamma); f\right)=2\sum_{j\geq1} \lambda_jd^{(1)}_{t_j}(X,Y)P_j^2.
\end{equation}
The contribution of $|B(\gamma)| \leq \sqrt{3}$ to the left-hand side of equation (\ref{eq:traceapplied}) is clearly $O(p)=O(\log{X})$. The contribution of $|B(\gamma)|>\sqrt{3}$ becomes
$$\frac{1}{R-r}\sum_{|B(\gamma)|>\sqrt{3}}\frac{B(\gamma)}{\sqrt{B^2(\gamma)-1}}\int_{r}^{R} \mathbf{1}\left(\sqrt{B^2(\gamma)-1}<v\right) \, dv.$$
Recall now that, for $|x| >\sqrt{3}$, we have
$$
\frac{x}{\sqrt{x^2-1}}
=\operatorname{sign}(x)+O(x^{-2}).
$$
Note further that for $|B(\gamma)|>1$ we have $\hbox{sign}(B(\gamma))=\hbox{sign}(ad)$. Hence,
\begin{align*}&\sum_{|B(\gamma)|>\sqrt{3}}\frac{B(\gamma)}{\sqrt{B^2(\gamma)-1}}\int_{r}^{R} \mathbf{1}\left(\sqrt{B^2(\gamma)-1}<v\right) \, dv \\
&=\sum_{|B(\gamma)|>\sqrt{3}} \hbox{sign}(ad)\int_{r}^{R} \mathbf{1}\left(\sqrt{B^2(\gamma)-1}<v\right) \, dv +O\left(\sum_{|B(\gamma)|>\sqrt{3}} \frac{R-r}{B^2(\gamma)} \right) \\
&=\sum_{|B(\gamma)|>\sqrt{3}} \hbox{sign}(ad)\int_{r}^{R} \mathbf{1}\left(\sqrt{B^2(\gamma)-1}<v\right) \, dv +O\left(Y \right).\end{align*}
A change of variables gives
\begin{align*}&\sum_{|B(\gamma)|>\sqrt{3}}\frac{B(\gamma)}{\sqrt{B^2(\gamma)-1}}\int_{r}^{R} \mathbf{1}\left(\sqrt{B^2(\gamma)-1}<v\right) \, dv \\
&=\sum_{|B(\gamma)|>\sqrt{3}}\hbox{sign}(ad)\int_{X}^{X+Y} \mathbf{1}\left(|B(\gamma)|<t\right) \frac{t \, dt}{\sqrt{t^2-1}} +O(Y). \end{align*}
Furthermore, noting that 
\begin{align*}\sum_{|B(\gamma)|>\sqrt{3}}\hbox{sign}(ad)\int_{X}^{X+Y} \mathbf{1}\left(|B(\gamma)|<t\right) \left( \frac{t}{\sqrt{t^2-1}}-1\right) dt \ll N(X+Y)\int_{X}^{X+Y} t^{-1} dt \ll Y, 
\end{align*}
we conclude that 
\begin{align}&\sum_{|B(\gamma)|>\sqrt{3}}\frac{B(\gamma)}{\sqrt{B^2(\gamma)-1}}\int_{r}^{R} \mathbf{1}\left(\sqrt{B^2(\gamma)-1}<v\right) \, dv \nonumber \\
&=\sum_{|B(\gamma)|>\sqrt{3}}\hbox{sign}(ad)\int_{X}^{X+Y} \mathbf{1}\left(|B(\gamma)|<t\right) \, dt +O(Y). \label{eq:vtot}\end{align}
By Lemma \ref{lemma:disjoint}, we have $|B(\gamma)|=\cosh{ \ell(\perp_\gamma)}$ whenever $|B(\gamma)|>1$. Hence, we have
\begin{equation} \label{eq:integraltocounting}\sum_{|B(\gamma)|>\sqrt{3}}\hbox{sign}(ad)\int_{X}^{X+Y} \mathbf{1}\left(|B(\gamma)|<t\right) \, dt=\int_{X}^{X+Y}N^{\Delta}(t) dt +O(Y), \end{equation}
where the error term accounts for the finitely many double cosets satisfying $1 < |B(\gamma)| \leq \sqrt{3}$. 

By combining equations (\ref{eq:traceapplied}), (\ref{eq:vtot}) and (\ref{eq:integraltocounting}), we have
$$\frac{1}{R-r}\int_{X}^{X+Y}N^{\Delta}(u)du=2\sum_{j} \lambda_jd^{(1)}_{t_j}( X,Y)P_j^2+O(\log{X}).$$
As $R-r=Y+O(YX^{-2})$ and $N^{\Delta}(t) \ll X$ for $t \in [X,X+Y]$,
it follows that
\begin{equation} \label{eq:averageoninterval}\frac{1}{Y}\int_{X}^{X+Y}N^{\Delta}(u)du=2\sum_{j\geq1} \lambda_jd^{(1)}_{t_j}( X,Y)P_j^2+O(\log{X}). \end{equation}

Put $b_{X}(t):=-2\alpha_X(1/2+it)$. We will now prove the following estimates for the coefficients $d^{(1)}_{t_j}(X,Y)$ and $b_{X/Y}(t_j)$.
\begin{lemma} \label{lemma:estimates}
 The following estimates hold uniformly for $1 \leq Y \leq X/2.$
    \begin{itemize}
  
    \item[\textup{(a)}] For $s=1/2+it$ with $1 \leq t \leq X^2$, we have $$2s(1-s)d^{(1)}_{t}(X,Y) X^{-1/2}
    = \textup{Re}\left(b_{X/Y}(t)X^{it}\right)+O\left(t^{-3/2}X^{-1/2}\log{X} +X^{-1}Y^{-1}t^{-1/2}\right).$$
    For fixed $0<t<1$, the same formula holds with error $O_t(X^{-1/2}\log{X})$.
     \item[\textup{(b)}] For fixed $s_j \in (1/2,1)$, we have \begin{align*}2s_j(1-s_j) d^{(1)}_{t_j}(X,Y) X^{-1/2}=-\alpha_{X/Y}(s_j)X^{s_j-1/2}-\alpha_{X/Y}(1-s_j)X^{1/2-s_j}
\\+O_{s_j}\left(X^{-1/2}\log{X} \right).\end{align*}
   \item[\textup{(c)}] For $s_j=1/2$, we have $$\frac{1}{2} d^{(1)}_{0}(X,Y) X^{-1/2}=-\kappa_{X/Y}\left(\log{X}-\eta_{X/Y}\right)+O\left(X^{-1/2}\log{X} \right).$$
    \item[\textup{(d)}] For $T>1$ and $X$ large enough,
    $$ X^{-1/2}\sum_{t_j>T} \lambda_j\left|d^{(1)}_{t_j}(X,Y)\right|P_j^2 \ll T^{-1/2}XY^{-1}.$$
    \item[\textup{(e)}] For $t \geq 1$, we have $$b_{X/Y}(t) \ll t^{-1/2} \textup{min}\left\{1, \frac{X}{Yt} \right\}, $$ and, therefore, for $T \geq 1$,
   $$\sum_{t_j>T}|b_{X/Y}(t_j)|P_j^2 \ll T^{-1/2}XY^{-1}.$$
\end{itemize}
\end{lemma}
\begin{proof}[Proof of Lemma \ref{lemma:estimates}]
First, note that using \cite[equation (32) and Lemma 3(b)]{voskou2026}, and following the argument in the proof of \cite[Lemma 8(b)]{voskou2026}, we have that \begin{equation} \label{eq:compactest}2s(1-s)d^{(1)}_{t}(X,Y) X^{-1/2}
=-\alpha_{X/Y}(s)X^{s-1/2}
-\alpha_{X/Y}(1-s)X^{1/2-s}
+O_{\mathcal S}(X^{-1/2}\log X),
\end{equation}
uniformly for $s$ in any compact subset
$
\mathcal S\subset\left\{s\in\mathbb C:0<\hbox{Re} (s)<1,\ s\ne\frac{1}{2}\right\}.
$
Indeed, the connection formula in the proof of \cite[Lemma 3(b)]{voskou2026} extends to this strip by analytic continuation, and the hypergeometric series converge locally uniformly there. We use the notation of \cite[\S 6]{voskou2026}, and in particular the functions $K_s(u),G_K(u,s),K_s(R,r),\gamma_K(s)$ and $C(s)$. For $w\in\{s,1-s\}$ and $v=\sqrt{U^2-1}$, with $U\in\{X,X+Y\}$, we have $G_K(v,1-w)=1+O_{\mathcal S}(X^{-2})$, so
$$
v^{1+w}G_K(v,1-w)=U^{1+w}+O_{\mathcal S}(1).
$$
The remaining terms in \cite[equation (32)]{voskou2026} are $O_{\mathcal S}(\log X)$ in total, since
$$
K_s(R,r)\ll_{\mathcal S}p\ll\log X,\qquad
\frac{R\log R-r\log r}{R-r}\ll\log X.
$$
Thus, equation (\ref{eq:compactest}) follows. This proves part (b) and part (a) for fixed $0<t<1$.

For $1 \leq t \leq X^2$, we estimate the errors at the two endpoints separately. By \cite[equation (32), Lemma 3(b), equation (37)]{voskou2026}, we have
$$
\begin{aligned}
d_t^{(1)}(X,Y)
&=-\sum_{w\in\{s,1-s\}}\gamma_K(1-w)
\frac{\left[v^{1+w}G_K(v,1-w)\right]_r^R}{R-r}\\
&\quad+O(t^{-7/2}\log X).
\end{aligned}
$$
Indeed, the terms involving $C(s)$ and the logarithms cancel, and the two terms involving $G_K(\sqrt2,w)$ are $O(t^{-7/2})$ by \cite[proof of Lemma 5(a)(ii),equation (39)]{voskou2026}.

For $v=r,R$, the ratio of successive absolute terms in the series \cite[equation (36)]{voskou2026} for $G_K(v,1-w)$ is at most
$$
\frac{|n+(1-w)/2-1|}{(n+1)v^2}
\le\frac{1+t/2}{X^2-1}
\le\frac34,\qquad n\ge0,
$$
for $X$ sufficiently large. Hence, $G_K(v,1-w)=1+O(t/X^2)$ and, with $U$ as above,
$$
v^{1+w}G_K(v,1-w)=U^{1+w}+O(tX^{-1/2}).
$$
By [Vos26, equation (39)], we have
$$
s(1-s)\gamma_K(1-w)\ll t^{-3/2}.
$$
After normalisation, the endpoint errors contribute
$$
\ll\frac{t^{-3/2}}{\sqrt X}
\frac{tX^{-1/2}}{Y}
=\frac1{XY\sqrt t}.
$$
Replacing $R-r$ by $Y$ costs $O(X^{-2}t^{-1/2})$, since $H_{X/Y}(w)\ll1$. Part (a) now follows.
    
    For part (c), we first calculate the Laurent expansion of $\alpha_{X/Y}(1/2+z)$. Using the definition of $\alpha_{X/Y}$ from equation (\ref{eq:hxaxdef}), we have
    $$\alpha_{X/Y}\left( \frac{1}{2}+z \right)=\frac{\kappa_{X/Y}}{2z}-\frac{\kappa_{X/Y}\eta_{X/Y}}{2}+O(z).
$$

Hence, for fixed $X$ and $Y$, the expression $$\alpha_{X/Y}\left( \frac{1}{2}+z \right)X^{z}+\alpha_{X/Y}\left( \frac{1}{2}-z \right)X^{-z}$$ is holomorphic near $z=0$. 

But $\left(\frac{1}{4}-z^2\right)d^{(1)}_{-iz}(X,Y) X^{-1/2}$ is also holomorphic by the definition of $d^{(1)}$. Therefore,
the function $$F(z)=2\left(\frac{1}{4}-z^2\right)d^{(1)}_{-iz}(X,Y) X^{-1/2}+\alpha_{X/Y}\left( \frac{1}{2}+z \right)X^{z}+\alpha_{X/Y}\left( \frac{1}{2}-z \right)X^{-z} $$ is holomorphic near $z=0$. The Laurent expansion above gives, for $z=0$,
$$F(0)=\frac{1}{2}d^{(1)}_{0}(X,Y) X^{-1/2}+\kappa_{X/Y}(\log X-\eta_{X/Y}).$$

By the maximum modulus principle in the region $|z|< \epsilon$ for some fixed, small enough $\epsilon$, we have 
$|F(0)| \ll \sup_{|z|=\epsilon}|F(z)|.$ On the other hand, by equation (\ref{eq:compactest}), we have $\sup_{|z|=\epsilon}|F(z)| \ll X^{-1/2}\log{X}$. Hence, $F(0)=O(X^{-1/2}\log X)$, which finishes the proof of part (c).

For part (d), note that the expression for $d_t^{(1)}(X,Y)$ in terms of $G_K$ in the proof of part (a) holds for all $t\geq1$, since the restriction $t\leq X^2$ is only used subsequently. Hence, by \cite[Lemma 5(a)(ii) and equation (39)]{voskou2026}, using $R-r\asymp Y$ and $p\ll\log X$, we obtain
$$
d_t^{(1)}(X,Y)\ll t^{-7/2}\left(\frac{X^{3/2}}{Y}+\log X\right)
\ll t^{-7/2}\frac{X^{3/2}}{Y},
$$
uniformly for $1\leq Y\leq X/2$. Part (d) now follows from Lemma 3 by a dyadic decomposition.
    
    Finally, for part (e), we apply Stirling's approximation formula to get $$c(1/2+it) \ll t^{-1/2}.$$
    We also have 
    $$H_{X/Y}(1/2+it) \ll \hbox{min}\left\{1, \frac{X}{Yt}\right\}.$$
    We then proceed as in part (d).
\end{proof}

We are ready to prove Theorem \ref{thm:generalaverageexpansion}.
\begin{proof}[Proof of Theorem \ref{thm:generalaverageexpansion}]
Consider the quantity
$$\mathcal{E}(X,Y)=\left| 2X^{-1/2}\sum_{t_j>0} \lambda_jd^{(1)}_{t_j}(X,Y)P_j^2 - \textup{Re}\sum_{t_j>0}b_{X/Y}(t_j)P_j^2X^{it_j}\right|. $$
Splitting both sums at $T=X^2$ and applying Lemma \ref{lemma:estimates}(a),(d),(e) combined with \cite[Lemma 13]{voskou2026}, we have that $$\mathcal{E}(X,Y) \ll X^{-1/2}\log{X}+Y^{-1}.$$ By Lemma \ref{lemma:estimates}(b),(c), the contribution of the eigenvalues with $s_j \in [1/2,1)$ is equal to 
\begin{align*}
&-\sum_{1/2<s_j<1}
\left(
\alpha_{X/Y}(s_j)X^{s_j-1/2}
+\alpha_{X/Y}(1-s_j)X^{1/2-s_j}
\right)P_j^{\,2}\\
&\quad-\kappa_{X/Y}
\left(\sum_{t_j=0}P_j^{\,2}\right)
(\log X-\eta_{X/Y})
+O(X^{-1/2}\log X).
\end{align*}
Noting that
$$
\operatorname{Re}\left(b_{X/Y}(t_j)X^{it_j}\right)
={}-\alpha_{X/Y}(s_j)X^{it_j}
-\alpha_{X/Y}(1-s_j)X^{-it_j},
$$
the first assertion of the theorem follows by combining the above with the equation (\ref{eq:averageoninterval}).
Finally, the inequality
$$\sum_{t_j>T}|\alpha_X(s_j)|P_j^{\,2}
\ll\frac{X}{\sqrt T}$$
follows directly from Lemma \ref{lemma:estimates}(e) with $Y=1$, and implies the absolute convergence of the series.
\end{proof}

For $X \geq 1$, define
$$\overline{N^{\Delta}}(\log{X}):=X^{-3/2}\int_{X}^{3X/2}N^{\Delta}(u) du.$$ 
This is a normalised average of $N^{\Delta}(u)$ over the interval $[X,3X/2]$.
A key ingredient in the proof of Theorem \ref{thm:infinitely many sign changes} is the following result, providing asymptotics for $\overline{N^{\Delta}}(y)$. In particular, if there are no small eigenvalues with nonzero corresponding periods, the function $\overline{N^{\Delta}}(y)$ can be approximated by an almost-periodic function. For related results on almost periodicity and asymptotic moments of integrated hyperbolic counting errors, see \cite{cherubini}.
\begin{corollary} \label{cor:almper}
    For $\overline{N^{\Delta}}(y)$ as above, we have
    \begin{align*}\overline{N^{\Delta}}(y)=&- \!\!\!\!\sum_{1/2<s_j<1}
\alpha(s_j)P_j^2e^{(s_j-1/2)y} \\
&-\kappa \left(\sum_{t_j=0}P_j^2\right)(y-\eta)+\textup{Re}\sum_{t_j>0}b(t_j)P_j^2e^{it_jy}+o(1)\end{align*}
    as $y \rightarrow \infty$, where \begin{equation} \label{coefb}\kappa=\kappa_2/2, \quad \eta=\eta_2, \quad\alpha(s)=\alpha_2(s)/2,
     \quad 
b(t)=-2\alpha\left(\frac{1}{2}+it\right)
.\end{equation}

Furthermore, \begin{equation} \label{best}\sum_{t_j>0}|b(t_j)|P_j^2< \infty . \end{equation}
\end{corollary}
\begin{proof}
    Take $X=e^y$ and $Y=X/2$ in Theorem \ref{thm:generalaverageexpansion}, and then divide by $2X^{1/2}$. The first assertion now follows by noting that for $1/2<s_j<1$, we have $e^{(1/2-s_j)y}=o(1)$, and that, for $s_j=1/2+it_j$ with $t_j>0$, $$
\alpha(s_j)e^{it_jy}+\alpha(1-s_j)e^{-it_jy}
=-\operatorname{Re}\left(b(t_j)e^{it_jy}\right).
$$
The second assertion follows directly from the second assertion of Theorem \ref{thm:generalaverageexpansion}.
\end{proof}
\begin{remark} \label{thm4c} Observe that  $\kappa$ is positive, and, for $1/2<s<1$, the coefficients $\alpha(s)$ are also positive. Therefore, if there is at least one eigenvalue $\lambda_j$ with $0<\lambda_j \leq 1/4$ and $P_j \neq 0$, the quantity $\overline{N^{\Delta}}(y)$ will be negative for $y$ large enough. Hence, in this case, $N^{\Delta}(X)$ cannot be nonnegative for all large enough $X$.
\end{remark}
\section{Proof of Theorems \ref{thm:infinitely many sign changes} and \ref{thm:below1/4}(a)} \label{section:proofof1and2a}
Meher and Murty \cite[Theorem 1.1]{murphy} give a criterion
for sign changes of a real sequence based on estimates for its first and second
moments. We prove Theorems \ref{thm:infinitely many sign changes} and \ref{thm:below1/4}(a) using a
continuous analogue of their argument.
To this end, we study the asymptotic first and second moments of the function $\overline{N^{\Delta}}(y)$.
\begin{lemma}\label{asmom}
    Suppose that $P_j=0$ for every $j$ with
    $0<\lambda_j\leq 1/4$. Then
    $\overline{N^{\Delta}}$ is bounded on $[0,\infty)$,
    and there exists a constant $L>0$ such that
    $$
        \lim_{H\to\infty}\sup_{Y\geq 0}
        \left|
            \frac{1}{H}\int_Y^{Y+H}
            \overline{N^{\Delta}}(y)\,dy
        \right|=0
    \quad
    \hbox{and}
    \quad
        \lim_{H\to\infty}\sup_{Y\geq 0}
        \left|
            \frac{1}{H}\int_Y^{Y+H}
            \overline{N^{\Delta}}(y)^2\,dy-L
        \right|=0.
    $$
\end{lemma}
\begin{proof}
    Write
    $$
A(y):=\hbox{Re}\sum_{t_j>0}b(t_j)P_j^{\,2}e^{it_jy}.
    $$
    By Corollary \ref{cor:almper} and the hypothesis on the small eigenvalues,
    $$
        \overline{N^{\Delta}}(y)=A(y)+r(y),
        \qquad r(y)=o(1).
    $$
    Moreover, by equation (\ref{best}), the series defining $A$ converges absolutely and
    uniformly on $\mathbb R$. In particular, $A$ is bounded.
    It follows
    that $\overline{N^{\Delta}}$ is also bounded.

    We first establish the required uniform moment limits
    for $A$. Grouping terms with the same spectral parameter,
    put
    $$
        a_t:=b(t)\sum_{t_j=t}P_j^{\,2},
    $$
    where $t$ ranges over the distinct positive spectral
    parameters. Then
    $$
        A(y)=\hbox{Re}\sum_{t>0}
        a_te^{ity},
        \qquad
        \sum_{t>0}|a_t|<\infty.
    $$
    For every nonzero real number $\omega$,
    $$
        \left|
            \frac1H\int_Y^{Y+H}e^{i\omega y}\,dy
        \right|
        =
        \left|
            \frac{e^{i\omega Y}(e^{i\omega H}-1)}
                 {i\omega H}
        \right|
        \leq \frac{2}{H|\omega|}.
    $$
    Thus the average of each nonconstant exponential tends
    to zero uniformly in $Y$.
Therefore,
     $$
        \lim_{H\to\infty}\sup_{Y\in\mathbb R}
        \left|
            \frac1H\int_Y^{Y+H}A(y)\,dy
        \right|=0.
    $$
    Indeed, truncate the series so that the sum of the
    absolute values of the omitted coefficients is less
    than $\epsilon$. The averages of the finitely
    many remaining nonconstant terms tend uniformly to zero
    by the preceding estimate.

    Similarly, the double series obtained by expanding $A(y)^2$ is
    also absolutely and uniformly convergent, and we have
    $$
        \lim_{H\to\infty}\sup_{Y\in\mathbb R}
        \left|
            \frac1H\int_Y^{Y+H}A(y)^2\,dy-L
        \right|=0,
    $$
    where
    \begin{equation}\label{ldef}
        L:=\frac12\sum_{t>0}|a_t|^2
        =\frac12\sum_{t>0}|b(t)|^2
        \left(\sum_{t_j=t}P_j^{\,2}\right)^2.
    \end{equation}

    We next transfer these limits from $A$ to $\overline{N^{\Delta}}$.
    Given $\epsilon>0$, choose $R>0$ such that
    $|r(y)|\leq\epsilon$ for $y\geq R$. For every
    $Y\geq0$,
    $$
        \frac1H\int_Y^{Y+H}|r(y)|\,dy
        \leq
        \frac1H\int_0^R|r(y)|\,dy+\epsilon.
    $$
    Consequently,
    $$
        \lim_{H\to\infty}\sup_{Y\geq0}
        \frac1H\int_Y^{Y+H}|r(y)|\,dy=0.
    $$
    Furthermore, since $\overline{N^{\Delta}}(y)$ and $A$ are bounded on $[0,\infty)$, there
    is a constant $K>0$ such that
    $$
        |\overline{N^{\Delta}}(y)^2-A(y)^2|
        =|r(y)|\,|\overline{N^{\Delta}}(y)+A(y)|
        \leq K|r(y)|.
    $$
    The asserted uniform limits for $\overline{N^{\Delta}}$ and $\overline{N^{\Delta}}^2$
    now follow from those for $A$ and $A^2$.
    
 It remains to show that $L>0$. It is enough to show that at least one of the summands in equation (\ref{ldef}) is not zero. To show this, note that $b(t) \neq 0$ for all $t>0$, and hence we need $P_j \neq 0$ for at least one $j$. If this is not the case, the right-hand side of Theorem \ref{modtrace} vanishes, meaning that the left-hand side must also vanish for any choice of $f$. Choose $f(v)=f_{\epsilon}(v)=\max \left\{ 1-(v-1)/\epsilon,0\right\}$. Then, for $u<1$, using integration by parts we have $$g(u;f_\epsilon)=2 \int_{0}^{\sqrt{\epsilon}}\frac{x^2f_{\epsilon}(x^2+1)}{(x^2+1-u)^{3/2}}dx=o_u(1)$$
 and, for $u>1+\epsilon$, we have that $g(u;f_\epsilon)$ vanishes. Noting that the values of $B^2(\gamma)$ are discrete we have that there is some $\epsilon>0$ such that $B^2(\gamma)$ takes no values in the interval $[1,1+\epsilon]$, with $\gamma$ running over nonidentity double cosets. Hence, for $\epsilon$ small enough, the left-hand side of Theorem \ref{modtrace}
is equal to $\hbox{len}(l)+o(1)$. As $\epsilon$ tends to $0$, this expression tends to $\hbox{len}(l)$, which is nonzero. This contradicts our assumption. Hence, $L>0$.
   
\end{proof}

We now finish the proof of Theorem \ref{thm:infinitely many sign changes} and Theorem \ref{thm:below1/4}(a).
    Suppose that $P_j=0$ for every $j$ with
    $0<\lambda_j\leq 1/4$. 
    By Lemma \ref{asmom}, there are constants $M>0$
    and $L>0$ such that $|\overline{N^{\Delta}}(y)|\leq M$ for $y\geq0$,
    and the first two moments converge uniformly over
    moving intervals to $0$ and $L$, respectively.
    Hence we may fix $H>0$ sufficiently large so that,
    for every $Y\geq0$,
    $$
        \left|\frac1H\int_Y^{Y+H}\overline{N^{\Delta}}(y)\,dy\right|
        <\frac{L}{4M},
        \qquad
        \frac1H\int_Y^{Y+H}\overline{N^{\Delta}}(y)^2\,dy>\frac L2.
    $$
    Since $\overline{N^{\Delta}}(y)^2\leq M|\overline{N^{\Delta}}(y)|$, it follows that
    $$
        \frac1H\int_Y^{Y+H}|\overline{N^{\Delta}}(y)|\,dy>\frac{L}{2M}.
    $$
   Therefore,
    $$    \frac{1}{H}\int_Y^{Y+H}\left| \overline{N^{\Delta}}(y)\right|\pm\overline{N^{\Delta}}(y)\,dy
        >\frac{L}{4M}.
    $$
    Thus, with $\delta:=L/(8M)$, every interval
    $[Y,Y+H]$ contains points $y_+$ and $y_-$ such that
    $$
        \overline{N^{\Delta}}(y_+)>\delta,
        \qquad \overline{N^{\Delta}}(y_-)<-\delta.
    $$
Equivalently, for every $X >1$, the interval $[X,e^{H}X]$ contains points $U_{\pm}$ such that
$$
        \int_{U_+}^{3U_+/2}N^\Delta(u)\,du
        >\delta U_+^{3/2},
        \qquad
        \int_{U_-}^{3U_-/2}N^\Delta(u)\,du
        <-\delta U_-^{3/2}.
    $$
    Consequently, there are points
    $x_\pm\in[U_\pm,3U_\pm/2] \subset [X,2e^{H}X]$ satisfying
    $$
        N^\Delta(x_+)>\delta\sqrt{U_+}
        \geq\delta\sqrt X,
        \qquad
        N^\Delta(x_-)<-\delta\sqrt{U_-}
        \leq-\delta\sqrt X.
    $$

   Therefore, we have that, if $P_j=0$ for every $j$ with
    $0<\lambda_j\leq 1/4$, then  there exist $X_0>0$ and $C>1$ such that, for every $X>X_0$, the function $N^\Delta(x)$ has a sign change in the window $x\in [X,CX]$, where $C=2e^H$. Considering the disjoint
intervals $[C^{2k},C^{2k+1}]\subseteq[1,X]$, we
obtain $\gg\log X$ sign changes up to $X$.

This proves Theorem \ref{thm:infinitely many sign changes},
since the hypothesis of Lemma \ref{asmom} is vacuously
satisfied when $\lambda_1>1/4$.

Finally, the sign changes established above exclude
an eventual bias towards opposite-side returns.
If the hypothesis of Lemma \ref{asmom} fails, such
a bias is excluded by Remark \ref{thm4c}.
This proves Theorem \ref{thm:below1/4}(a).

\section{Two weaker notions of bias}
We now turn to the two weaker notions of bias introduced in Section~1,
which allow us to establish analogues of Theorem~\ref{thm:below1/4}(b) for the full
range $\lambda_1(M)\leq 1/4$. We shall first consider the question of
natural density and then that of smoothed counting.

Throughout this section, for $X>0$, let
$$
M^\Delta(X):=
-\sum_{0<\lambda_j<1/4} c(s_j)P_j^2 X^{s_j}
-\frac{\pi}{\sqrt{2}\,\Gamma(3/4)^4}
\left(\sum_{\lambda_j=1/4}P_j^2\right)X^{1/2}\log X,
$$
where $c(s)$ is defined in equation~(1), and let
$$
E^\Delta(X):=N^\Delta(X)-M^\Delta(X).
$$
\subsection{Proof of Theorem \ref{thm:fullmeasure}} \label{section:proofofthmfullmeasure}

The key in the proof of Theorem \ref{thm:fullmeasure} is the following mean-square estimate, which saves a logarithm compared with the bound obtained from \cite[Theorem 4]{voskou2026}. In short, the logarithmic saving comes from applying the corresponding large sieve inequality (\cite[Theorem 3]{lekkas2024}) to the entire spectral sum, thereby avoiding the application of Cauchy–Schwarz over dyadic intervals.

\begin{theorem} \label{thm:meanvalueest}
    $$\frac{1}{X}\int_{X}^{2X}\left| E^{\Delta}(x)\right|^2 dx \ll X\log{X}. $$
\end{theorem}
\begin{proof}
    We refine the proof of \cite[Theorem 4]{voskou2026}. Let $X,T>1$, let $R$ be a positive integer and let $(a_j)_j$ be a sequence of complex numbers. Applying the large sieve inequality \cite[Theorem 3]{lekkas2024} with $m=1$, $\delta=X/(2R)$ and
$$
x_k=X+\frac{kX}{R},\qquad k=1,\ldots,R,
$$
we obtain
    $$
\frac{X}{R}\sum_{k=1}^{R}
\left|\sum_{0<t_j\le T}
a_jP_jx_k^{it_j}\right|^2
\ll_{l,\Gamma}
X\left(\frac{T}{R}+1\right)
\sum_{0<t_j\le T}|a_j|^2.
$$
Letting $R\to\infty$ with $X$ and $T$ fixed, we obtain by Riemann integration that
$$
\frac1X\int_X^{2X}
\left|\sum_{0<t_j\le T}
a_jP_jx^{it_j}\right|^2\,dx
\ll_{l,\Gamma} \sum_{0<t_j\le T}|a_j|^2.
$$
In particular, taking $a_j=b(t_j)P_j$ for $t_j\geq1$ and $a_j=0$ otherwise, where $b(t)\ll t^{-1/2}$ for $t\geq1$, and using \cite[Lemma 13]{voskou2026}, we have, by partial summation,

\begin{equation} \label{eq:integralsieve}
\frac1X\int_X^{2X}
\left|\sum_{1\leq t_j\leq T}
b(t_j)P_j^{\,2}x^{it_j}\right|^2dx
\ll\sum_{1\leq t_j\leq T}
\frac{P_j^{\,2}}{t_j}
\ll_{l,\Gamma} \log(2T).
\end{equation}
    We will now approximate $x^{-1/2}E^{\Delta}(x)$ by a sum of the form $\sum
b(t_j)P_j^{\,2}x^{it_j}$. To do so, we apply Theorem \ref{thm:generalaverageexpansion} to the interval $[x,x+x/X]$. We obtain, uniformly for $x \in [X,2X]$, the expansion
$$
E^\Delta(x)
={}-2x^{1/2}\operatorname{Re}
\sum_{1\leq t_j\leq X^2}
\alpha_X(s_j)P_j^{\,2}x^{it_j}
+O\left(X^{1/2}+N(x+2)-N(x)\right).
$$
Since $\alpha_X(1/2+it) \ll t^{-1/2}$ for $t \geq 1$, we can apply equation (\ref{eq:integralsieve}) for $b(t)=\alpha_X(1/2+it)$ and $T=X^2$. This gives
$$
\frac1X\int_X^{2X}|E^\Delta(x)|^2\,dx
\ll X\log X+
\frac1X\int_X^{2X}(N(x+2)-N(x))^2\,dx.
$$
Finally, by Theorem \ref{thm:counting}, we have 
$$
\int_X^{2X}(N(x+3)-N(x))^2\,dx
\ll X\int_X^{2X}(N(x+3)-N(x))\,dx
\ll X\int_{2X}^{2X+3}N(x)\,dx
\ll X^2. $$
This concludes the proof of the theorem.
\end{proof}
Note now that, since $-M^{\Delta}(x)$ is nonnegative, if $N^{\Delta}(x) \geq 0$ we also have $|E^{\Delta}(x)| \geq |M^{\Delta}(x)| $. Hence, 
$$\int_{X}^{2X}\left| E^{\Delta}(x)\right|^2 dx \gg \textup{meas}
\{x\in[X,2X]:N^{\Delta}(x)\geq0\} (M^{\Delta}(X))^2. $$

Combining this with Theorem \ref{thm:meanvalueest}, we get
$$\textup{meas}
\{x\in[X,2X]:N^{\Delta}(x)\geq0\} \ll \frac{X^2 \log{X}}{(M^{\Delta}(X))^2}.$$
Theorem \ref{thm:fullmeasure} now follows from Theorem \ref{thm:clt}.

\subsection{Proof of Theorem \ref{thm:smoothedcounting}}
Let $
\psi\in C_c^\infty([0,\infty))$ be a nonnegative function satisfying
$\int_0^\infty\psi(t)\,dt=1$. As in Section \ref{section:intro}, for $X \geq 0$, define
$$N^{\Delta}_{\psi}(X):=\int_{0}^{\infty}N^{\Delta}(uX)\psi(u) du.$$ 
A key ingredient in the proof of Theorem \ref{thm:smoothedcounting} is the following result, providing asymptotics for $N^{\Delta}_{\psi}(X)$. 
\begin{theorem} \label{thm:asymptoticsforsmoothcounting}
We have

\begin{align*}
N^{\Delta}_{\psi}(X)
=M^{\Delta}_{ \psi}(X)+O_\psi(X^{1/2}),
\end{align*}
where $$M^{\Delta}_{ \psi}(X)=-\sum_{1/2<s_j<1}
c(s_j)\widehat\psi(s_j+1)
P_j^{\,2}X^{s_j}-\frac{\pi\widehat\psi(3/2)}{\sqrt{2}\Gamma(3/4)^4}
\left(\sum_{\lambda_j=1/4}P_j^{\,2}\right)
X^{1/2}\log X,$$
and $\widehat{\psi}$ is the Mellin transform of $\psi$, given by $$
\widehat\psi(s)=\int_0^\infty\psi(u)u^{s-1}\,du.$$
\end{theorem}

\begin{proof}
Let $M^{\Delta}$ and $E^{\Delta}$ be as in Section \ref{section:proofofthmfullmeasure}, and let
$$
F(X):=\int_0^X N^\Delta(u)\,du,
$$
so that, in the notation of Section \ref{section:asymptforaverage} we have

$$\overline{N^{\Delta}}(\log{X})=X^{-3/2}\left(F(3X/2)-F(X) \right).$$
By Corollary \ref{cor:almper}, we have
\begin{equation}\label{eq:integratederror}
\int_X^{3X/2}E^{\Delta}(u)\,du\ll X^{3/2}.
\end{equation}
Indeed, in the notation of Corollary \ref{cor:almper}, we have
$$
\alpha(s)=c(s)\int_1^{3/2}u^s\,du,
\qquad
\kappa=\frac{\pi}{\sqrt{2}\Gamma(3/4)^4}
\int_1^{3/2}u^{1/2}\,du,
$$
while the contribution of the eigenvalues $\lambda_j>1/4$
to the normalised average is bounded by the absolute
convergence of the series given by equation (\ref{best}).

Let $K$ be a positive integer such that $(2/3)^KX\asymp 1$.
Applying \eqref{eq:integratederror} successively, we obtain

\begin{align*}
\int_0^X E^{\Delta}(u)\,du
&=\sum_{k=0}^{K-1}
\int_{(2/3)^{k+1}X}^{(2/3)^kX}E^{\Delta}(u)\,du+O(1)\\
&\ll X^{3/2}\sum_{k=0}^{\infty}
\left(\frac23\right)^{3k/2}\\
&\ll X^{3/2}.
\end{align*}

Consequently, for $X\geq 0$, we have
\begin{equation}\label{eq:asymptoticprimitive}
F(X)=\int_0^X M^{\Delta}(u)\,du+O(1+X^{3/2}).
\end{equation}

By integration by parts and \eqref{eq:asymptoticprimitive},
we deduce that

\begin{align*}
N^{\Delta}_{\psi}(X)
&=\frac{1}{X}\int_0^\infty\psi(u)\,dF(uX)\\
&=-\frac{1}{X}\int_0^\infty F(uX)\psi'(u)\,du\\
&=-\frac{1}{X}\int_0^\infty
\left(\int_0^{uX}M^{\Delta}(v)\,dv\right)\psi'(u)\,du
+O_\psi(X^{1/2})\\
&=\int_0^\infty M^{\Delta}(uX)\psi(u)\,du+O_\psi(X^{1/2}),
\end{align*}

where in the last equality we integrated by parts once more.

Finally, observing that
$$
\int_0^\infty (uX)^s\psi(u)\,du
=X^s\widehat\psi(s+1)
$$
and

\begin{align*}
\int_0^\infty (uX)^{1/2}\log(uX)\psi(u)\,du
&=X^{1/2}\left(
\widehat\psi(3/2)\log X+\widehat\psi'(3/2)
\right)\\
&=\widehat\psi(3/2)X^{1/2}\log X
+O_\psi(X^{1/2}),
\end{align*}

we obtain the desired result.
\end{proof}

We are now ready to prove Theorem \ref{thm:smoothedcounting}.
\begin{proof}[Proof of Theorem \ref{thm:smoothedcounting}]
    Suppose first that $\lambda_1(M)>1/4$. By Corollary \ref{cor:almper}, we have
$$
\overline{ N^\Delta}(y)=A(y)+o(1),
$$
where
$$
A(y):=\operatorname{Re}\sum_{t_j>0}
b(t_j)P_j^{\,2}e^{it_jy}.
$$
By equation (\ref{best}), the series defining $A$ converges absolutely and uniformly on $\mathbb R$. In particular, $A$ is uniformly continuous. Recall from the proof of Theorem \ref{thm:infinitely many sign changes} that there exists $\delta>0$ such that, for arbitrarily large $y_+$ and $y_-$, we have
$$
\overline{N^\Delta}(y_+)>\delta,\qquad
\overline{N^\Delta}(y_-)<-\delta.
$$
Hence, for some sufficiently small fixed $\epsilon>0$, we have
$$
\pm\overline{N^\Delta}(y_\pm+\log u)>\delta/2
$$
for all $u\in[1,1+\epsilon]$ and sufficiently large $y_\pm$.

Choose an admissible $\psi$, i.e. $
\psi\in C_c^\infty([0,\infty))$ with 
$\int_0^\infty\psi(t)\,dt=1$ and $\psi \geq 0$, that is supported in $[1,1+\epsilon]$. By Fubini's theorem, we have
$$
\begin{aligned}
X^{-3/2}\int_X^{3X/2}N^{\Delta}_{\psi}(t)\,dt
&=X^{-3/2}\int_0^\infty\psi(u)
\int_X^{3X/2}N^\Delta(ut)\,dt\,du\\
&=\int_0^\infty u^{1/2}
\overline{N^\Delta}(\log X+\log u)\psi(u)\,du.
\end{aligned}
$$
Taking $X=e^{y_\pm}$, we conclude that $N^{\Delta}_{\psi}(X)$ takes both signs for arbitrarily large $X$. This proves the second part of the Theorem.

Suppose now that $\lambda_1(M)\leq1/4$. By Theorem \ref{thm:clt}, there exists a density-one collection of primitive closed geodesics $l$ for which
$$
\sum_{\lambda_j=\lambda_1}P_j^{\,2}>0.
$$
For any such $l$, Theorem \ref{thm:asymptoticsforsmoothcounting} gives
$$
N^{\Delta}_{\psi}(X)\sim
\begin{cases}
\displaystyle
-c(s_1)\widehat\psi(s_1+1)
\left(\sum_{\lambda_j=\lambda_1}P_j^{\,2}\right)
X^{s_1},
&\lambda_1<1/4,\\[12pt]
\displaystyle
-\frac{\pi\widehat\psi(3/2)}
{\sqrt2\,\Gamma(3/4)^4}
\left(\sum_{\lambda_j=1/4}P_j^{\,2}\right)
X^{1/2}\log X,
&\lambda_1=1/4.
\end{cases}
$$
Since $\widehat\psi(s)>0$ for every $s>0$, the leading coefficient is strictly negative in both cases. This proves the first part of the theorem.
\end{proof}

\section{Pairs with maximum number of small eigenvalues and no bias}

We recall Buser's construction of a closed hyperbolic surface of genus $g$ with $2g-3$ arbitrarily small positive eigenvalues \cite{Buser1977}. By \cite{OtalRosas2009} this is the maximal number of small eigenvalues on a surface of genus $g$. From the analysis above, we see that to prove Theorem \ref{thm:spectral-gap-no-bias}, we will need to force $\lambda_{2g-3}\leq 1/4$ and $\int_l *du_j=0$ for every $j=0,\ldots,2g-3$. 

Let $P_\epsilon$ be a hyperbolic pair of pants with all three boundary geodesics of length $\epsilon$. Its first Dirichlet eigenvalue $\mu_\epsilon$ tends to 0 as $\epsilon \to0.$ This follows from the variational principle by using functions that are 1 away from the cuffs, and that vanish on them; the details can be found in \cite{Buser1977,OtalRosas2009}. We choose $\epsilon$ such that $\mu_\epsilon <1/4$ and choose $v$ to be the corresponding positive $L^2$-normalized eigenfunction satisfying
\begin{align*}
  \begin{dcases}
    \Delta v = \mu_\epsilon  v & \text{in } P_\epsilon,\\
    v=0 & \text{on }\partial P_\epsilon.
  \end{dcases}
\end{align*}
By gluing $2g-2$ copies of $P_\epsilon$ along their cuffs, we obtain a closed oriented hyperbolic surface $M$ of genus $g$.

For each $0\leq j\leq 2g-3$, define
$$
f_j = \begin{dcases} v & \text{on the $j$-th copy of $P_\epsilon $},\\
0 & \text{on the other copies of $P_\epsilon $}.
\end{dcases}
$$
Applying the minimal principle
$$
\lambda_{2g-3} \leq \max_{0\leq j\leq 2g-3} \frac{\int_M |\nabla f_j|^2}{\int_M |f_j|^2}
$$
for any collection of functions $f_j\in H^1(M)$ with supports of measure zero pairwise intersections \cite[Theorem 3.34]{Bergeron2011}, we obtain that $\lambda_{2g-3}\leq \mu_\epsilon\leq 1/4$.

The next step is to force the vanishing of periods through symmetry. Each pair of pants $P_\epsilon$ has an isometric reflection $\rho$ that exchanges front and back while keeping the seams fixed. Since the first Dirichlet eigenvalue is simple and $v$ is positive and normalized, we have $v\circ \rho=v$.

When gluing the $2g-2$ copies of $P_\epsilon $ together, we can ensure that the seams match and that the reflection symmetries extend to a global isometry $\sigma$ for the whole surface. The fixed set of this isometry is the collection of simple closed geodesics given by the matching of the seams. At each point of such a geodesic $l$, the reflection keeps the tangent vector fixed and reverses the normal vector. Hence, for any eigenfunction $u_j$ of the Laplacian that is invariant under the reflection, we have $\partial_{\boldsymbol{n}} u_j = 0$ along $l$. 

Since $v\circ \rho=v$, it follows that each function $f_j$ as constructed above is even (i.e., $f_j\circ \sigma=f_j$). The Laplacian commutes with the global isometry $\sigma$. Applying the minimal principle to the $\sigma$-even subspace yields $2g-2$ linearly independent even eigenfunctions with eigenvalues at most $\mu_\epsilon$. By \cite{OtalRosas2009}, these eigenfunctions span the entire spectral subspace corresponding to eigenvalues at most $1/4$, and hence Theorem \ref{thm:spectral-gap-no-bias} follows from the argument in Section \ref{section:proofof1and2a}.

\printbibliography
\end{document}